\documentclass[11pt]{article}
\usepackage[T1]{fontenc}
\usepackage[utf8]{inputenc}
\usepackage{lmodern}
\usepackage{amsmath,amssymb,amsthm,mathtools,mathrsfs}
\usepackage{enumitem}
\usepackage{microtype}
\usepackage{needspace}
\usepackage{aliascnt}
\usepackage[a4paper,margin=1.03in]{geometry}
\usepackage[colorlinks=true,linkcolor=blue,citecolor=blue,urlcolor=blue]{hyperref}
\usepackage[nameinlink,capitalise,noabbrev]{cleveref}
\newtheorem{theorem}{Theorem} % global theorem numbering
\newtheorem{proposition}{Proposition}[section]
\newaliascnt{lemma}{proposition}
\newtheorem{lemma}[lemma]{Lemma}
\aliascntresetthe{lemma}
\newaliascnt{corollary}{proposition}

\aliascntresetthe{corollary}
\theoremstyle{definition}
\newaliascnt{definition}{proposition}

\aliascntresetthe{definition}
\theoremstyle{remark}
\newaliascnt{remark}{proposition}

\aliascntresetthe{remark}
\newcommand{\Z}{\mathbb Z}

\newcommand{\F}{\mathbb F}
\newcommand{\Lam}{\Lambda}
\newcommand{\EL}{\operatorname{EL}}
\newcommand{\Frac}{\operatorname{Frac}}
\newcommand{\GL}{\operatorname{GL}}
\newcommand{\ord}{\operatorname{ord}}

\newcommand{\vi}{\vskip 0.1in \noindent}

\newcommand{\Cen}{\operatorname{C}}
\newcommand{\wt}{\widetilde}
\numberwithin{equation}{section}
\setlist[enumerate]{leftmargin=2.1em,itemsep=3pt,topsep=4pt}
\title{From Wehrfritz's Theorem to a Nonsofic Group}
\author{G\'abor Elek }

\date{}

\begin{document}
\maketitle
\begin{abstract}
We show that a cocycle twist can destroy the local residual finiteness
of matrix groups guaranteed by Wehrfritz's theorem. For an explicit
torsion-free metabelian group $\Gamma$ and a field $K$ satisfying
Wehrfritz's hypotheses, every finitely generated subgroup of
$\GL_n(\Frac(K[\Gamma]))$ is residually finite. However, for a twisted
group algebra of the same $\Gamma$ over $K$, with quotient division ring
$D$, the group $\GL_n(D)$ is not even LEF for any $n\geq 1$.
We also construct a finitely generated Kazhdan subgroup of
$\GL_7(D)$ whose quotient by an infinite elementary abelian normal
subgroup is nonsofic.
\end{abstract}
\vi
\vi
\tableofcontents
\section{Introduction}
\label{sec:intro}

We use the following group-theoretic consequence of Wehrfritz's theorem
\cite{Wehrfritz}, together with Mal'cev's theorem \cite{Malcev}.
Let $\Gamma$ be a torsion-free solvable group of finite rank, and let
$K$ be a field whose characteristic does not belong to the Pr\"ufer
spectrum of $\Gamma$. The group algebra $K[\Gamma]$ has an Ore quotient
division ring
\[
    D_0=\Frac(K[\Gamma]).
\]
For every $n\geq1$, \emph{every finitely generated subgroup of
$\GL_n(D_0)$ is residually finite}. Equivalently, each $\GL_n(D_0)$
is locally residually finite. The group-theoretic terms in this
statement are recalled in \cref{subsec:wehrfritz}.

We investigate what happens if \(K[\Gamma]\) is replaced by a twisted
group algebra \(K^\omega[\Gamma]\). This is the \(K\)-algebra with basis
\(\{u_g:g\in\Gamma\}\) and multiplication
\[
   u_g u_h=\omega(g,h)u_{gh},
\]
where \(\omega:\Gamma\times\Gamma\to K^\times\) is a scalar
\(2\)-cocycle. The group in our example is
\begin{equation}\label{eq:Gamma-intro}
  \Gamma=\Z[1/3]^2\rtimes\Z,
  \qquad j\cdot(r,s)=(3^jr,3^{-j}s).
\end{equation}
It is torsion-free, metabelian, and of finite rank, and its spectrum
consists of the single prime \(3\). Thus Wehrfritz's theorem applies
to its ordinary group algebra in characteristic two.

\Needspace{12\baselineskip}
\begin{theorem}[Failure of local residual finiteness after twisting]
\label{thm:wehrfritz-failure}
There are a locally finite field $K$ of characteristic two and a
$K^\times$-valued $2$-cocycle $\omega$ on the group
$\Gamma$ in \eqref{eq:Gamma-intro} with the following properties.
\begin{enumerate}[label=\textup{(\roman*)}]
\item The twisted group algebra $A=K^\omega[\Gamma]$ is a finitely
  generated $\F_2$-domain, and its Ore quotient division ring
  $D=\Frac(A)$ is countable and algebraically amenable over $\F_2$.
\item For every $n\geq1$, the group $\GL_n(D)$ is not LEF, and
  therefore is not locally residually finite.
\item For the ordinary group algebra of the same $\Gamma$ over the
  same field $K$, every finitely generated subgroup of
  $\GL_n(D_0)$, where $D_0=\Frac(K[\Gamma])$, is residually finite
  for every $n\geq1$.
\end{enumerate}
\end{theorem}

Here LEF means \emph{locally embeddable into finite groups}; see
\cref{subsec:kun-thom}. The failure of LEF in
\Cref{thm:wehrfritz-failure} is witnessed by a finitely generated
solvable subgroup of $D^\times$, which is itself amenable and sofic.

In 2026, OpenAI gave the first construction of a nonsofic group
\cite{OpenAINonsofic}. The matrix groups over the amenable division
ring in \Cref{thm:wehrfritz-failure} are natural candidates for nonsoficity. We
conjecture that \(\GL_n(D)\) is nonsofic for some \(n\geq1\).
What we can prove is that a finitely generated subgroup of
\(\GL_7(D)\) has a nonsofic quotient with an especially simple
kernel.

\begin{theorem}[A nonsofic quotient of an amenable-division-ring matrix group]
\label{thm:nonsofic-quotient}
For the division ring \(D\) of \Cref{thm:wehrfritz-failure} there are a finitely
generated subgroup \(\wt G\leq\EL_7(D)\) and an infinite elementary
abelian normal \(2\)-subgroup \(N\lhd\wt G\) such that
\[
       G=\wt G/N
\]
is nonsofic. The groups \(\wt G\) and \(G\) both have Kazhdan's
property \(\mathrm{(T)}\); neither is LEF nor has a nontrivial finite
quotient.
\end{theorem}

The nonsoficity proof uses the centralizer theorem of Kun and Thom and
the property \(\mathrm{(T)}\) theorem of Ershov and Jaikin-Zapirain.
Both are stated in \cref{subsec:kun-thom}. The group \(\wt G\) really
is a subgroup of \(\GL_7(D)\), whereas \(G\) is an abstract quotient;
we do not assert that \(\wt G\) is nonsofic.

The construction of \(A\) and \(D\) occupies \cref{sec:twisted}, and
\cref{sec:finite} proves \Cref{thm:wehrfritz-failure}. In \cref{sec:matrix} we introduce
the matrix groups and establish their structural properties. Finally,
\cref{sec:Q} constructs the matrix needed for the Kun--Thom argument
and proves \Cref{thm:nonsofic-quotient}.
\vi
This article was written in late October 2026 as part of a pilot project exploring the possible role of AI in mathematical research. GPT-6 Sol addressed the mathematical difficulties, while I read the arguments carefully and worked with the model through an extended dialogue to make the exposition clear and readable; the accompanying Lean verification is available at [https://github.com/GaborElek/wehrfritz-nonsofic].

\section{Preliminaries}
\label{sec:prelim}

\subsection{The hypotheses of Wehrfritz's theorem}
\label{subsec:wehrfritz}

A group \(\Gamma\) has \emph{finite (Pr\"ufer) rank} if there is an
integer \(r\) such that every finitely generated subgroup of
\(\Gamma\) can be generated by at most \(r\) elements. A \emph{section}
of \(\Gamma\) is a quotient \(H/N\), where \(N\lhd H\leq\Gamma\).
The Pr\"ufer \(p\)-group \(C_{p^\infty}\) is the union of the cyclic
groups of orders \(p,p^2,\ldots\). The \emph{spectrum}
\(\sigma(\Gamma)\) is the set of primes \(p\) for which
\(C_{p^\infty}\) occurs as a section of \(\Gamma\). The fact that
\(\sigma(\Gamma)=\{3\}\) in our example will be proved in
\cref{lem:gamma-rank}.

A domain \(S\) satisfies the \emph{right Ore condition} if
\(aS\cap bS\neq0\) whenever \(a,b\in S\setminus\{0\}\); the left
condition is defined with \(Sa\) and \(Sb\). If both conditions hold,
\(S\) embeds in its classical quotient division ring \(\Frac(S)\).

A group $E$ is \emph{residually finite} if, for each $g\in E$
with $g\ne1$, there is a homomorphism from $E$ to a finite group
whose value at $g$ is not the identity. The group $E$ is
\emph{locally residually finite} if every finitely generated subgroup
of $E$ is residually finite.

For the algebraic amenability assertion we use the following
finite-dimensional analogue of F\o lner sets \cite{ElekAmenability}. A unital algebra
\(S\) over a field \(k\) is \emph{algebraically amenable} if for every
finite subset \(T\subseteq S\) containing \(1\) and every
\(\varepsilon>0\) there is a nonzero finite-dimensional
\(k\)-subspace \(W\subseteq S\) satisfying
\begin{equation}\label{eq:algebra-amenability}
 \dim_k\biggl(\sum_{a\in T}aW\biggr)
       \leq(1+\varepsilon)\dim_k W.
\end{equation}
We will need the corresponding estimate for right multiplication as
well. It will follow directly from the two-sided F\o lner condition
for the group used in the construction.

\subsection{The Kun--Thom theorem and nonsofic groups}
\label{subsec:kun-thom}

A group \(E\) is \emph{LEF} if, for every finite set \(F\subseteq E\),
there are a finite group \(P\) and an injective map
\(\phi:F\to P\) such that
\(\phi(gh)=\phi(g)\phi(h)\) whenever \(g,h,gh\in F\).
Soficity is a weaker approximation property, in which multiplication
is required to hold up to a small normalized Hamming error in finite
symmetric groups. In particular, every LEF group is sofic, as is
every amenable group. Every locally residually finite group is LEF:
given a finite subset $F$ of such a group, finitely many finite
quotients of $\langle F\rangle$ separate all pairs of distinct
elements of $F$, and their product gives an injective partial
homomorphism on $F$. We shall use no other part of the definition
of soficity.

For \(H\leq G\), write
\begin{equation}\label{eq:compression}
   P_H=\{g\in G:gHg^{-1}\subseteq H\}.
\end{equation}
This is a semigroup, called the \emph{compression semigroup} of \(H\).
We say that \(H\) is \emph{infranormal in \(G\)} if \(P_H\)
generates \(G\) as a group. Notice that the inverses of elements of
\(P_H\) may be used to generate \(G\), although those inverses need
not lie in \(P_H\).

The group-theoretic input to our nonsoficity proof is the following
result of Kun and Thom \cite{KunThom}.

\begin{theorem}[Kun--Thom]
\label{thm:KT}
Let \(G\) be a sofic group with Kazhdan's property
\(\mathrm{(T)}\), and let \(H\leq G\) be an infranormal subgroup
with property \(\mathrm{(T)}\). Then the centralizer
\(\Cen_G(H)\) is normal in \(G\).
\end{theorem}

Thus, in order to prove that a Kazhdan group \(G\) is nonsofic, it is
enough to find an infranormal Kazhdan subgroup \(H\) whose
centralizer is not normal. Our construction follows this route.
We will produce \(G\) as a quotient of a block matrix group over two
rings \(A\subsetneq R\). The subgroup \(H\) will use coefficients
from \(A\), while a larger diagonal block will use \(R\).
The strict inclusion makes the centralizer nonnormal; a suitable
matrix over \(R\) will make \(H\) infranormal. This describes the
nonsoficity argument without the matrix calculation which will
appear in \cref{sec:Q}.

We write \(\EL_n(S)\) for the subgroup of \(\GL_n(S)\) generated
by the elementary matrices
\[
   e_{ij}(a)=I_n+aE_{ij},\qquad i\neq j,\quad a\in S.
\]
Here and throughout, rings are associative with identity and need
not be commutative. The property \(\mathrm{(T)}\) input is
\cite[Theorem 1.1]{ErshovJaikin}.

\begin{theorem}[Ershov--Jaikin-Zapirain]
\label{thm:EJZ}
If \(S\) is a finitely generated associative unital ring and
\(n\geq3\), then \(\EL_n(S)\) has Kazhdan's property
\(\mathrm{(T)}\).
\end{theorem}

\noindent\textbf{Definition (relative property \(\mathrm{(T)}\)).}
Let \(B\leq E\). The pair \((E,B)\) has \emph{relative property
\(\mathrm{(T)}\)} if there are a finite set \(Q\subseteq E\) and a
number \(\delta>0\) with the following property. For every unitary
representation \(\pi:E\to\mathcal U(\mathcal H)\), if a unit vector
\(\xi\in\mathcal H\) satisfies
\[
  \max_{q\in Q}\|\pi(q)\xi-\xi\|\leq\delta,
\]
then there is a nonzero vector \(\eta\in\mathcal H\) such that
\(\pi(b)\eta=\eta\) for all \(b\in B\). In particular, \(E\) has
Kazhdan's property \(\mathrm{(T)}\) when the pair \((E,E)\) has
relative property \(\mathrm{(T)}\); see
\cite[Proposition~14.1.2(b)]{AnantharamanPopa}.

We use the following theorem of Kassabov \cite{Kassabov}.

\begin{theorem}[Kassabov]\label{thm:Kassabov}
Let \(S\) be a finitely generated associative unital ring. Both pairs
\[
 \bigl(\EL_3(S)\ltimes S^3,S^3\bigr),\qquad
 \bigl(\EL_3(S)\ltimes S^{1\times3},S^{1\times3}\bigr)
\]
have relative property \(\mathrm{(T)}\). The actions on columns
and rows are \(v\mapsto gv\) and \(w\mapsto wg^{-1}\), respectively.
\end{theorem}

These are the cases \((p,q)=(3,1)\) and \((1,3)\) of Kassabov's
matrix-module theorem; see also \cite[Appendix A, Proposition 8.1]{ErshovJaikin}.
They will be used with \(S=A\) and \(S=R\) in \cref{subsec:property-T}.

\section{The twisted group algebra and its amenable division ring}
\label{sec:twisted}

\subsection{The coefficient field and its character}

Let \(\Lam=\Z[1/3]\). All rings considered in this section have
characteristic two. Let \(\overline{\F}_2\) be the algebraic closure
of \(\F_2\).

\begin{lemma}\label{lem:character}
There are elements \(\zeta_m\in\overline{\F}_2\), \(m\geq1\), such
that
\[
 \ord(\zeta_m)=3^m,\qquad \zeta_{m+1}^3=\zeta_m.
\]
The field
\[
   K=\bigcup_{m\geq1}\F_2(\zeta_m)
\]
is countable and locally finite, and the rule
\begin{equation}\label{eq:chi}
   \chi\left(\frac{a}{3^m}\right)=\zeta_{m+1}^{\,a}
   \qquad(a\in\Z,\ m\geq0)
\end{equation}
defines a character \(\chi:(\Lam,+)\to K^\times\). In particular,
\(\chi(1)=\zeta_1\) and \(\chi(3^{-m})=\zeta_{m+1}\).
\end{lemma}

\begin{proof}
The multiplicative group of \(\overline{\F}_2\) contains roots of
unity of every odd order. The cube map from the roots of order dividing
\(3^{m+1}\) onto those of order dividing \(3^m\) is surjective.
Starting with a primitive cube root gives the compatible sequence.
Every \(\F_2(\zeta_m)\) is a finite field, and these fields form an
increasing sequence, proving the assertion about \(K\).

If \(a/3^m=3a/3^{m+1}\), then
\(\zeta_{m+2}^{3a}=\zeta_{m+1}^a\). This checks that
\eqref{eq:chi} is independent of the presentation of the fraction;
taking a common denominator then gives
\(\chi(r+s)=\chi(r)\chi(s)\).
\end{proof}

Write \(\zeta=\zeta_1\). We will frequently use
\begin{equation}\label{eq:zeta}
     \zeta^3=1,\qquad \zeta\neq1,
     \qquad \zeta^2+\zeta+1=0.
\end{equation}

\subsection{The algebra and the underlying group}

Let \(B\) be the \(K\)-vector space with basis
\(\{U^rV^s:(r,s)\in\Lam^2\}\), where \(U^0=V^0=1\).
Define multiplication on the basis by
\begin{equation}\label{eq:B-mult}
   (U^rV^s)(U^uV^v)
       =\chi(-us)U^{r+u}V^{s+v}.
\end{equation}

\begin{lemma}\label{lem:twisted-assoc}
Formula \eqref{eq:B-mult} defines an associative unital
\(K\)-algebra. The elements \(U^r,V^s\) are invertible and
\begin{equation}\label{eq:UV}
   U^rU^u=U^{r+u},\qquad V^sV^v=V^{s+v},
   \qquad U^rV^s=\chi(rs)V^sU^r.
\end{equation}
There is a \(K\)-algebra automorphism \(\sigma\) of \(B\) with
\[
    \sigma(U^r)=U^{3r},\qquad
    \sigma(V^s)=V^{s/3},\qquad \sigma|_K=\mathrm{id}.
\]
\end{lemma}

\begin{proof}
We first check associativity. For three basis elements, formula
\eqref{eq:B-mult} gives
\[
\begin{aligned}
 &((U^rV^s)(U^uV^v))(U^wV^z)\\
 &\qquad=\chi(-us-w(s+v))U^{r+u+w}V^{s+v+z},
\end{aligned}
\]
whereas
\[
\begin{aligned}
 &(U^rV^s)((U^uV^v)(U^wV^z))\\
 &\qquad=\chi(-wv-(u+w)s)U^{r+u+w}V^{s+v+z}.
\end{aligned}
\]
The two scalar coefficients agree, since
\[
 -us-w(s+v)=-wv-(u+w)s.
\]
Thus multiplication is associative on basis elements, and hence
on all of $B$ by bilinearity. The element $U^0V^0$ is the identity,
since $\chi(0)=1$.

Taking appropriate indices equal to zero in \eqref{eq:B-mult},
we obtain
\[
 U^rU^u=U^{r+u},\qquad V^sV^v=V^{s+v}.
\]
In particular, $U^{-r}$ and $V^{-s}$ are the respective inverses.
Moreover,
\[
 (U^r)(V^s)=U^rV^s,\qquad
 (V^s)(U^r)=\chi(-rs)U^rV^s,
\]
which proves the commutation relation in \eqref{eq:UV}.

Finally, define the $K$-linear map $\sigma:B\to B$ on basis
elements by
\[
 \sigma(U^rV^s)=U^{3r}V^{s/3}.
\]
Applying \eqref{eq:B-mult}, we see that
\[
\begin{aligned}
\sigma(U^rV^s)\sigma(U^uV^v)
 &=\chi(-(3u)(s/3))U^{3(r+u)}V^{(s+v)/3}\\
 &=\sigma((U^rV^s)(U^uV^v)).
\end{aligned}
\]
Thus $\sigma$ preserves multiplication. It is bijective, with
inverse given by
\[
 U^rV^s\longmapsto U^{r/3}V^{3s}.
\]
Therefore $\sigma$ is a $K$-algebra automorphism.
\end{proof}

For $g=(r,s)$ and $h=(u,v)$ in the additive group $\Lam^2$, define
\[
    \alpha(g,h)=\chi(-us).
\]
The associativity calculation in \cref{lem:twisted-assoc} verifies
that $\alpha$ is a normalized $2$-cocycle. Identifying the basis
element $U^rV^s$ with $(r,s)$ gives
\[
    B=K^\alpha[\Lam^2].
\]
The automorphism $\sigma$ of $B$ is induced by the group
automorphism $\theta(r,s)=(3r,s/3)$ of $\Lam^2$, which preserves
$\alpha$.

\begin{lemma}\label{lem:skew-Laurent}
Let $A=B[t,t^{-1};\sigma]$ be the standard skew Laurent extension
of $B$ associated with $\sigma$ \cite[Chapter~1]{GoodearlWarfield}.
Then $A$ is a unital associative
$K$-algebra containing $B$, and $t$ is a unit of $A$ satisfying
\begin{equation}\label{eq:skew-Laurent}
 tbt^{-1}=\sigma(b)\qquad(b\in B).
\end{equation}
Every element of $A$ has a unique expression
$\sum_{j\in\Z}b_jt^j$ with finitely many nonzero coefficients
$b_j\in B$.
\end{lemma}

\begin{proof}
Let $A$ be the $K$-vector space
\[
             A=\bigoplus_{j\in\Z}Bt^j,
\]
where the symbols $t^j$ are formal and $Bt^j$ denotes a copy
of $B$. On homogeneous elements define
\begin{equation}\label{eq:skew-product}
             (bt^i)(ct^j)=b\,\sigma^i(c)t^{i+j},
             \qquad b,c\in B,\quad i,j\in\Z,
\end{equation}
and extend multiplication by distributivity. This formula makes
sense for negative $i$ because $\sigma$ is an automorphism.
For $b,c,d\in B$ and $i,j,k\in\Z$, the two products
$((bt^i)(ct^j))(dt^k)$ and $(bt^i)((ct^j)(dt^k))$ both equal
\[
             b\,\sigma^i(c)\,\sigma^{i+j}(d)t^{i+j+k}.
\]
Thus multiplication is associative. The identity element of $A$ is $1_Bt^0$.
The elements $t=1_Bt^1$ and $t^{-1}=1_Bt^{-1}$ are mutual
inverses, and \eqref{eq:skew-product} gives
$tbt^{-1}=\sigma(b)$ for any $b\in B$. Finally, the embedding
$b\mapsto bt^0$ is injective by the direct-sum definition
of $A$.
\end{proof}

Let
\begin{equation}\label{eq:xyz}
     x=U^1,\qquad y=V^1,\qquad \zeta=\zeta_1.
\end{equation}
The defining relations give
\begin{equation}\label{eq:basic-relations}
  xy=\zeta yx,\qquad txt^{-1}=x^3,
  \qquad t^{-1}yt=y^3.
\end{equation}
Since $\sigma$ fixes $K$, the element $\zeta$ is central in $A$.

\begin{lemma}\label{lem:gamma-rank}
The group
\[
 \Gamma=\Lam^2\rtimes\Z,
 \qquad (r,s,j)(u,v,k)
    =(r+3^ju,\ s+3^{-j}v,\ j+k)
\]
is torsion-free and metabelian. Its Pr\"ufer rank is at most
three, and \(\sigma(\Gamma)=\{3\}\).
\end{lemma}

\begin{proof}
The normal subgroup \(\Lam^2\) and the quotient \(\Z\) are
abelian, so \(\Gamma\) is metabelian. An element of finite order
projects to a torsion element of \(\Z\) and must therefore lie in
the torsion-free group \(\Lam^2\).

Every finitely generated subgroup of $\Lam$ is cyclic: a finite
collection of fractions has a common denominator $3^m$. Hence
$\Lam$ has Pr\"ufer rank one, and $\Lam^2$ has rank at most two.
Finite Pr\"ufer rank is preserved under group extensions, with
$\operatorname{rk}(G)\leq\operatorname{rk}(N)+
\operatorname{rk}(G/N)$ for $N\lhd G$; see
\cite[Section~5.1]{LennoxRobinson}. Applying this fact to
$1\to\Lam^2\to\Gamma\to\Z\to1$ gives
$\operatorname{rk}(\Gamma)\leq 2+1=3$.

The quotient \(\Lam/\Z\) is the Pr\"ufer \(3\)-group, so
\(3\in\sigma(\Gamma)\). Suppose a section \(H/N\) is a
Pr\"ufer \(p\)-group. Its image in the cyclic group
\(\pi(H)/\pi(N)\), for the projection \(\pi:\Gamma\to\Z\),
must be trivial. Thus \(H=N(H\cap\Lam^2)\), and the section is
already a section of \(\Lam^2\). For \(p\neq3\), every
homomorphism \(\Lam^2\to C_{p^\infty}\) has finite image:
it is determined by the images of the two standard generators,
and division by \(3\) is unique in a Pr\"ufer \(p\)-group.
To pass to subgroups of \(\Lam^2\), we use the following standard
extension theorem: if \(H\) is a subgroup of an abelian group \(M\)
and \(C\) is a divisible abelian group, then every homomorphism
\(H\to C\) extends to a homomorphism \(M\to C\)
(Baer's theorem; \cite[Theorem~4.1.2]{RobinsonCourse}).
Here we apply the theorem with \(M=\Lam^2\) and
\(C=C_{p^\infty}\). Thus any homomorphism from a subgroup of
\(\Lam^2\) to \(C_{p^\infty}\) is the restriction of a
homomorphism whose image we have already shown to be finite.
Consequently no such subgroup can have a Pr\"ufer \(p\)-group
as a quotient, so \(p\neq3\) cannot belong to the spectrum.
\end{proof}

\begin{lemma}\label{lem:twist}
The algebra \(A\) is the twisted group algebra
\(K^\omega[\Gamma]\), with basis
\(u_{(r,s,j)}=U^rV^st^j\) and cocycle
\begin{equation}\label{eq:omega}
  \omega\bigl((r,s,j),(u,v,k)\bigr)
                  =\chi(-3^j us).
\end{equation}
\end{lemma}

\begin{proof}
Move \(t^j\) past \(U^uV^v\) using
\eqref{eq:skew-Laurent} and apply \eqref{eq:B-mult}:
\[
 (U^rV^st^j)(U^uV^vt^k)
 =\chi(-3^jus)\,U^{r+3^ju}V^{s+3^{-j}v}t^{j+k}.
\]
The scalar is central and nonzero, and associativity proves the
\(2\)-cocycle identity.
\end{proof}

\subsection{Finite generation and units}

\begin{lemma}\label{lem:A-gen}
The algebra \(A\) is generated over \(\F_2\) by
\(x,x^{-1},y,y^{-1},t,t^{-1}\). In particular, it is countable.
\end{lemma}

\begin{proof}
Conjugation by powers of \(t\) gives, for \(m\geq0\),
\begin{equation}\label{eq:small-powers}
    t^{-m}xt^m=U^{3^{-m}},\qquad
    t^myt^{-m}=V^{3^{-m}}.
\end{equation}
Their integral powers generate all \(U^r,V^s\) with
\(r,s\in\Lam\). Moreover,
\[
  [U^{3^{-m}},V^1]=\chi(3^{-m})=\zeta_{m+1},
\]
where \([a,b]=aba^{-1}b^{-1}\). Thus the generated
\(\F_2\)-algebra contains \(\F_2(\zeta_m)\) for every \(m\),
and hence contains \(K\), then \(B\), and finally \(A\).
\end{proof}

\begin{lemma}\label{lem:A-units}
Both \(B\) and \(A\) are domains. Their units are exactly
\begin{equation}\label{eq:unit-description}
 \begin{split}
   B^\times&=\{cU^rV^s:c\in K^\times,\ r,s\in\Lam\},\\
   A^\times&=\{bt^j:b\in B^\times,\ j\in\Z\}.
 \end{split}
\end{equation}
Consequently, if \(p(X)\in K[X]\) is a nonzero polynomial with
at least two terms and distinct exponents, then \(p(x)\) is not a
unit of \(A\); the analogous assertion holds for \(p(y)\).
\end{lemma}

\begin{proof}
Give \(\Lam^2\) the lexicographic order. For a nonzero element
of \(B\), denote by \(m(f)\) and \(M(f)\) the least and greatest
indices in its finite support. Since the order is translation
invariant and the scalars in \eqref{eq:B-mult} are nonzero, the
extremal terms in a product cannot cancel. Therefore
\[
  m(fg)=m(f)+m(g),\qquad M(fg)=M(f)+M(g).
\]
In particular, \(fg\neq0\). If \(fg=1\), then
\((M(f)-m(f))+(M(g)-m(g))=0\); both summands are nonnegative,
so both vanish. Thus each factor is a scalar monomial, giving the
first description in \eqref{eq:unit-description}.

The same argument with the smallest and largest Laurent degrees in
\(t\) shows that \(A\) is a domain and an invertible element of
\(A\) has a single Laurent degree. Its coefficient must be a unit
of \(B\), as asserted. Finally, distinct powers of \(x\) (or of
\(y\)) have distinct monomial indices, so a polynomial with two or
more terms is not a scalar monomial.
\end{proof}

\subsection{Ore fractions and amenability}

\begin{proposition}\label{prop:amenability}
The algebra \(A\) satisfies both Ore conditions and is algebraically
amenable over \(\F_2\). Its quotient division ring
\(D=\Frac(A)\) is countable and algebraically amenable over
\(\F_2\).
\end{proposition}

\begin{proof}
Since \(\Gamma\) is solvable, it is amenable. Fix a finite
\(T\subset A\) with \(1\in T\), and choose a finite subset
\(F\subset\Gamma\) containing the supports of all elements of
\(T\). Given \(\varepsilon>0\), take a finite nonempty
F\o lner set \(E\subset\Gamma\) for which
\(\lvert FE\rvert\leq(1+\varepsilon)\lvert E\rvert\).
Choose a finite subfield \(K_0\subseteq K\) containing the
coefficients of \(T\) and the finitely many values
\(\omega(g,h)\), \(g\in F,h\in E\). The space
\[
       W=\bigoplus_{h\in E}K_0u_h
\]
has dimension \(\lvert E\rvert[K_0:\F_2]\), while
\(\sum_{a\in T}aW\) is contained in
\(\bigoplus_{g\in FE}K_0u_g\). This proves
\eqref{eq:algebra-amenability}. For right multiplication we choose a right F\o lner set and
enlarge \(K_0\) to contain the corresponding cocycle values; the
same estimate then holds with \(EF\) in place of \(FE\).

Since $A$ is a domain by \cref{lem:A-units}, the left Ore
condition follows from \cite[Lemma~2.1]{ElekAmenability}.
The right F\o lner estimate shows that the opposite ring
$A^{\mathrm{op}}$ is also an amenable domain, so the same lemma
gives the right Ore condition. The classical quotient division
ring $D=\Frac(A)$ is algebraically amenable by
\cite[Proposition~2.1]{ElekAmenability}.
Finally, $D$ is countable because each of its elements is a fraction
of two elements of the countable domain $A$.
\end{proof}

\section{Failure of local residual finiteness}
\label{sec:finite}

\subsection{A non-LEF subgroup of in the multiplicative subgroup of $D$}

\begin{lemma}[Finite-group obstruction]\label{lem:finite-group}
Suppose \(a,b,c,z\) belong to a finite group and satisfy
\begin{equation}\label{eq:fg-obstruction}
  cac^{-1}=a^3,\qquad [a,b]=z,\qquad
  [z,a]=[z,b]=1,\qquad z^3=1.
\end{equation}
Then \(z=1\).
\end{lemma}

\begin{proof}
Let \(m=\ord(a)\). Since \(a\) and \(a^3\) are conjugate,
\(3\nmid m\). Centrality of \(z\) with \(a,b\) gives
\(1=[a^m,b]=z^m\). As \(z^3=1\) and \(\gcd(m,3)=1\),
we have \(z=1\).
\end{proof}

\begin{proposition}\label{prop:J-nonlef}
The finitely generated subgroup
\(J=\langle x,y,t\rangle\leq D^\times\) is solvable and non-LEF.
Consequently \(\GL_n(D)\) is non-LEF for every \(n\geq1\).
\end{proposition}

\begin{proof}
Set \(a=x\), \(b=y\), \(c=t\), and
\(z=[x,y]=\zeta\). By \cref{eq:zeta,eq:basic-relations}
these elements satisfy \eqref{eq:fg-obstruction}, with \(z\neq1\).
If \(J\) were LEF, choose a finite set containing these elements,
the identity, and all partial products needed for the relations.
An injective partial homomorphism into a finite group would preserve
the relations and keep \(z\) distinct from the identity, contrary to
\cref{lem:finite-group}.

By \cref{lem:A-units}, every unit of \(A\) has the form
\(cu_g\), where \(c\in K^\times\) and \(g\in\Gamma\).
Since \(u_gu_h=\omega(g,h)u_{gh}\), the map
\(cu_g\mapsto g\) defines a surjective group homomorphism
\(A^\times\to\Gamma\) with kernel \(K^\times\).
Thus \(A^\times\) is a central extension of the metabelian
group \(\Gamma\) by the abelian group \(K^\times\), and is
therefore solvable. In particular, \(J\) is solvable.
Finally \(J\subseteq D^\times\) embeds in every
\(\GL_n(D)\); the LEF property passes to subgroups.
\end{proof}

\subsection{An obstruction in elementary matrix groups}

\begin{lemma}\label{lem:diag-comm}
If \(u,v\) are units in a unital ring \(S\), then
\[
             \operatorname{diag}([u,v],1)\in\EL_2(S).
\]
\end{lemma}

\begin{proof}
For any unit \(v\in S\), direct multiplication gives
\[
e_{12}(v)e_{21}(-v^{-1})e_{12}(v)
 =\begin{pmatrix}0&v\\-v^{-1}&0\end{pmatrix}.
\]
Applying this identity with \(v=-1\), and multiplying the two
resulting matrices, we obtain
\[
\operatorname{diag}(v,v^{-1})\in\EL_2(S).
\]
Now let \(d=\operatorname{diag}(u,1)\). For every \(a\in S\),
\[
 d e_{12}(a)d^{-1}=e_{12}(ua),\qquad
 d e_{21}(a)d^{-1}=e_{21}(au^{-1}).
\]
Thus conjugation by \(d\) preserves \(\EL_2(S)\). Consequently,
the commutator of \(d\) with \(\operatorname{diag}(v,v^{-1})\)
belongs to \(\EL_2(S)\). This commutator equals
\[
 d\operatorname{diag}(v,v^{-1})d^{-1}
 \operatorname{diag}(v^{-1},v)
 =\operatorname{diag}(uvu^{-1}v^{-1},1)
 =\operatorname{diag}([u,v],1),
\]
which proves the lemma.
\end{proof}

\begin{proposition}\label{prop:EL-nonlef}
The group \(\EL_3(A)\) is not LEF.
\end{proposition}

\begin{proof}
Consider the three elementary matrices
\[
 a=\operatorname{diag}(x^2,1,1),\qquad
 b=\operatorname{diag}(y^2,1,1),\qquad
 c=\operatorname{diag}(t,1,t^{-1}).
\]
Here \(x^2=[t,x]\) and \(y^2=[t^{-1},y]\), so
\cref{lem:diag-comm} gives \(a,b\in\EL_3(A)\).
The standard factorization of
\(\operatorname{diag}(t,t^{-1})\) in the first and third
coordinates gives \(c\in\EL_3(A)\). Moreover,
\[
 z=[a,b]=\operatorname{diag}(\zeta^4,1,1)
          =\operatorname{diag}(\zeta,1,1)\neq I_3.
\]
We have \(cac^{-1}=a^3\), \(z^3=I_3\), and \(z\) commutes
with \(a,b\). The finite-group obstruction
\cref{lem:finite-group}, applied to a finite set of partial
products, proves the assertion.
\end{proof}

\subsection*{Proof of Theorem~\ref{thm:wehrfritz-failure}}

By \cref{lem:gamma-rank,lem:twist,lem:A-gen,lem:A-units},
\(\Gamma\) has the required structure and \(A\) is the indicated
finitely generated twisted group algebra and a domain.
\Cref{prop:amenability} gives the countable, algebraically amenable
Ore division ring $D$. By \cref{prop:J-nonlef}, none of the groups
$\GL_n(D)$ is LEF. They cannot be locally residually finite,
since every locally residually finite group is LEF.

The group $\Gamma$ is torsion-free solvable of finite rank, with
spectrum $\{3\}$, whereas $\operatorname{char}(K)=2$.
The group-theoretic consequence of Wehrfritz's theorem stated in
\cref{sec:intro} therefore shows that every finitely generated
subgroup of $\GL_n(D_0)$ is residually finite, where
$D_0=\Frac(K[\Gamma])$. This proves the theorem.\qed

\section{A Kazhdan matrix group and its abelian quotient}
\label{sec:matrix}

\subsection{The larger coefficient ring}
\label{subsec:larger-ring}

Let \(A\) be the algebra defined above, and let \(D\) be the
quotient division ring constructed in Section~\ref{sec:twisted}.
The elements \(x,y,t\in A\) were defined in \eqref{eq:xyz}. Set
\begin{equation}\label{eq:def-pq}
 \begin{gathered}
    p_x=x^2+x+1,\qquad p_y=y^2+y+1,\\
    q_1=t^{-1}p_x,\qquad q_2=tp_y,
 \end{gathered}
\end{equation}
and define a subring of \(D\) by
\begin{equation}\label{eq:def-R}
             R=A[q_1^{-1},q_2^{-1}]\subseteq D.
\end{equation}
This means the subring \emph{of \(D\)} generated by \(A\) and the
two displayed inverses. By \cref{lem:A-units}, neither \(q_1\)
nor \(q_2\) is a unit in \(A\). Thus
\begin{equation}\label{eq:proper-ring}
       A\subsetneq R,\qquad q_1^{-1},q_2^{-1}\in R\setminus A.
\end{equation}
The ring \(R\) is a finitely generated \(\F_2\)-domain, because
it is generated by these two additional elements over the finitely
generated subring \(A\subseteq D\).

\subsection{Block matrices}
\label{subsec:blocks}

For \(1\leq i,j\leq3\), let \(e_i\in R^3\) be the standard
column vector with a \(1\) in position \(i\), and let
\(E_{ij}\in M_3(R)\) be the matrix unit with a \(1\) in position
\((i,j)\); all other entries are zero. For \(i\neq j\) and
\(a\in R\), the elementary matrix is
\(e_{ij}(a)=I_3+aE_{ij}\). When we use \(e_{ij}(a)\) for a
\(7\)-by-\(7\) matrix, the same notation means
\(I_7+aE_{ij}\), with \(E_{ij}\) the corresponding
\(7\)-by-\(7\) matrix unit.

For this inclusion \(A\subsetneq R\), consider the matrices
with diagonal block sizes \(3,3,1\):
\begin{equation}\label{eq:Gtilde}
 \wt G=\left\{
 \begin{pmatrix}
     \ell&X&z\\ 0&r&v\\ 0&0&1
 \end{pmatrix}:
 \begin{array}{l}
     \ell\in\EL_3(A),\quad r\in\EL_3(R),\\
     X\in M_3(R),\quad v,z\in R^3
 \end{array}\right\}.
\end{equation}
All vectors are columns. Write an element as
\(g(\ell,r,X,v,z)\). Direct multiplication gives
\begin{equation}\label{eq:block-product}
\begin{split}
 g(\ell,r,X,v,z)g(\ell',r',X',v',z')
  =g\bigl(&\ell\ell',rr',\ell X'+Xr',\\
           &rv'+v,\ell z'+Xv'+z\bigr).
\end{split}
\end{equation}
The multiplication formula and the invertibility of the diagonal
blocks show that these matrices form a subgroup of \(\GL_7(R)\).
We now verify that this subgroup lies in \(\EL_7(R)\).

Define five block maps:
\begin{equation}\label{eq:block-maps}
\begin{aligned}
 L(\ell)&=\begin{pmatrix}\ell&0&0\\0&I_3&0\\0&0&1\end{pmatrix},
 &M(r)&=\begin{pmatrix}I_3&0&0\\0&r&0\\0&0&1\end{pmatrix},\\[4pt]
 U(X)&=\begin{pmatrix}I_3&X&0\\0&I_3&0\\0&0&1\end{pmatrix},
 &V(v)&=\begin{pmatrix}I_3&0&0\\0&I_3&v\\0&0&1\end{pmatrix},\\[4pt]
 Z(z)&=\begin{pmatrix}I_3&0&z\\0&I_3&0\\0&0&1\end{pmatrix}.
\end{aligned}
\end{equation}
Here \(L,M\) are group embeddings and \(U,V,Z\) are embeddings
of additive groups. All five families consist of products of
elementary \(7\)-by-\(7\) matrices over \(R\). Indeed, \(L(\ell)\)
and \(M(r)\) are obtained by placing products of elementary
\(3\)-by-\(3\) matrices in the respective diagonal blocks.
Writing \(X=(X_{ij})\), \(v=(v_i)\), and \(z=(z_i)\), we have
\[
 U(X)=\prod_{i,j=1}^{3}e_{i,3+j}(X_{ij}),\qquad
 V(v)=\prod_{i=1}^{3}e_{3+i,7}(v_i),\qquad
 Z(z)=\prod_{i=1}^{3}e_{i,7}(z_i).
\]
To obtain an arbitrary element \(g(\ell,r,X,v,z)\), start with
the block diagonal matrix \(L(\ell)M(r)\). Multiplication on the
left by \(U(Xr^{-1})\) inserts the desired \((1,2)\) block, since
\((Xr^{-1})r=X\):
\[
 U(Xr^{-1})L(\ell)M(r)
 =\begin{pmatrix}\ell&X&0\\0&r&0\\0&0&1\end{pmatrix}.
\]
Next, multiplication on the left by \(V(v)\) inserts the
\((2,3)\) block without changing the other blocks:
\[
 V(v)U(Xr^{-1})L(\ell)M(r)
 =\begin{pmatrix}\ell&X&0\\0&r&v\\0&0&1\end{pmatrix}.
\]
Finally, multiplication on the left by \(Z(z)\) inserts the
\((1,3)\) block. Thus
\begin{equation}\label{eq:factorization}
 g(\ell,r,X,v,z)=Z(z)V(v)U(Xr^{-1})L(\ell)M(r).
\end{equation}
This proves that \(\wt G\subseteq\EL_7(R)\) and that these five
families generate \(\wt G\).

\begin{lemma}\label{lem:block-relations}
The following identities hold in \(\wt G\):
\begin{align}
 [U(X),V(v)]&=Z(Xv),
 &L(\ell)U(X)L(\ell)^{-1}&=U(\ell X),\notag\\
 L(\ell)Z(z)L(\ell)^{-1}&=Z(\ell z),
 &M(r)U(X)M(r)^{-1}&=U(Xr^{-1}),\label{eq:block-conjugations}\\
 M(r)V(v)M(r)^{-1}&=V(rv).
 \notag
\end{align}
Also, \(L\) commutes with \(M\) and \(V\), and each of
\(M,U,V\) commutes with \(Z\).
For \(a\neq b\), \(1\leq i\leq3\), and \(c\in R\), one has
\begin{equation}\label{eq:root-commutators}
 \begin{split}
 [M(e_{ab}(c)),U(E_{ia})]&=U(-cE_{ib}),\\
 [M(e_{ab}(c)),V(e_b)]&=V(ce_a).
 \end{split}
\end{equation}
\end{lemma}

\begin{proof}
Multiplication of the matrices in \eqref{eq:block-maps} gives
\[
 U(X)V(v)=
 \begin{pmatrix}I_3&X&Xv\\0&I_3&v\\0&0&1\end{pmatrix},
 \qquad
 V(v)U(X)=
 \begin{pmatrix}I_3&X&0\\0&I_3&v\\0&0&1\end{pmatrix}.
\]
Since $Z(Xv)$ commutes with $U(X)$ and $V(v)$, the first
identity follows. The remaining identities in
\eqref{eq:block-conjugations}, and the stated commutation relations,
follow by multiplication of the corresponding block matrices.
For \eqref{eq:root-commutators}, put $r=e_{ab}(c)=I_3+cE_{ab}$.
As $a\ne b$, we have $r^{-1}=I_3-cE_{ab}$, and hence
\[
 E_{ia}r^{-1}=E_{ia}-cE_{ib},\qquad
 re_b=e_b+ce_a.
\]
Therefore
\[
 \begin{aligned}
 M(r)U(E_{ia})M(r)^{-1}&=U(E_{ia}-cE_{ib}),\\
 M(r)V(e_b)M(r)^{-1}&=V(e_b+ce_a).
 \end{aligned}
\]
Taking commutators yields \eqref{eq:root-commutators}.
\end{proof}

\subsection{The quotient and its centralizer}
\label{subsec:centralizer}

Define
\begin{equation}\label{eq:def-N}
            N=Z(A^3)\leq\wt G.
\end{equation}

\begin{lemma}\label{lem:normal-subgroup}
The subgroup \(N\) is normal in \(\wt G\) and is an infinite
elementary abelian \(2\)-group. Consequently, the quotient
\(G=\wt G/N\) is well defined. The maps \(L,M,U,V\) remain
injective in \(G\), while
\begin{equation}\label{eq:Z-mod}
        Z(z)=1\ \text{in }G \quad\Longleftrightarrow\quad z\in A^3.
\end{equation}
\end{lemma}

\begin{proof}
By \cref{lem:block-relations}, for \(w\in R^3\) we have
\[
  L(\ell)Z(w)L(\ell)^{-1}=Z(\ell w),\qquad
  [M(r),Z(w)]=[U(X),Z(w)]=[V(v),Z(w)]=1.
\]
The elements \(Z(z)\) also commute with \(Z(w)\). Since
\(\ell A^3=A^3\) for every \(\ell\in\EL_3(A)\) and the five
block families generate \(\wt G\), it follows that \(N\) is normal.
The additive group of the infinite \(\F_2\)-vector space \(A^3\) is elementary
abelian of exponent two. The other four block subgroups have
trivial intersection with \(N\), and \(Z\) is injective before
taking the quotient. This proves the remaining assertions.
\end{proof}

In \(G\) we retain the same notation for the images of the
block maps. Let
\begin{equation}\label{eq:def-H}
 H=\bigl\langle L(\EL_3(A)),U(M_3(A))\bigr\rangle\leq G.
\end{equation}
The two generating subgroups form the semidirect product
\begin{equation}\label{eq:H-form}
        H\cong\EL_3(A)\ltimes M_3(A),
\end{equation}
where \(\ell\) acts on \(X\) by left multiplication. Indeed,
the corresponding subgroup of \(\wt G\) has zero last column
and therefore meets \(N\) trivially.

\begin{proposition}\label{prop:centralizer}
\begin{equation}\label{eq:centralizer}
          \Cen_G(H)\cap V(R^3)=V(A^3).
\end{equation}
Moreover, \(\Cen_G(H)\) is not normal in \(G\).
\end{proposition}

\begin{proof}
For \(v\in A^3\), the element \(V(v)\) commutes with the
\(L\)-block, and
\([U(X),V(v)]=Z(Xv)=1\) in \(G\) for \(X\in M_3(A)\).
Conversely, suppose \(v=(v_1,v_2,v_3)^{\mathsf T}\in R^3\)
and \(V(v)\in\Cen_G(H)\). For each \(j=1,2,3\),
we have \(U(E_{1j})\in H\). Hence
\[
  1=[U(E_{1j}),V(v)]
   =Z(E_{1j}v)=Z(v_je_1),
\]
by \eqref{eq:block-conjugations}. By \eqref{eq:Z-mod},
\(v_je_1\in A^3\), so \(v_j\in A\) for every \(j\).
Thus \(v\in A^3\), proving \eqref{eq:centralizer}.

Choose \(c\in R\setminus A\), and let
\(s=M(e_{12}(c))\), \(j=V(e_2)\), and \(h=U(E_{11})\).
Then \(j\in\Cen_G(H)\), but
\[
 sjs^{-1}=V(e_2+ce_1),\qquad
 [h,sjs^{-1}]=Z(ce_1)\neq1.
\]
Thus the centralizer is not normal.
\end{proof}

\subsection{Property \texorpdfstring{$\mathrm{(T)}$}{(T)}}
\label{subsec:property-T}

We use the relative property \(\mathrm{(T)}\) theorem of Kassabov
stated in \cref{thm:Kassabov}, together with the following standard
observation about bounded products of subgroups (see also
\cite{Shalom}).

\begin{lemma}\label{lem:bounded-relative}
Let \(E\) be a group and let \(B_1,\ldots,B_s\leq E\). Suppose that
for each \(i\) there is a subgroup \(E_i\leq E\) such that
\(B_i\lhd E_i\) and \((E_i,B_i)\) has relative property
\(\mathrm{(T)}\). If every element of \(E\) is a product of at most
\(m\) elements of \(\bigcup_i B_i\), for some fixed \(m\), then
\(E\) has property \(\mathrm{(T)}\).
\end{lemma}

\begin{proof}
For each $i$, relative property $\mathrm{(T)}$ gives a finite
set $Q_i\subseteq E_i$ and a number $\delta_i>0$ as in the
definition in Section~\ref{subsec:kun-thom}. Thus, whenever a
unitary representation $\rho$ of $E_i$ has no nonzero
$B_i$-fixed vector, every $\eta$ satisfies
\begin{equation}\label{eq:relative-gap}
 \delta_i\|\eta\|\leq
 \max_{q\in Q_i}\|\rho(q)\eta-\eta\|.
\end{equation}
Indeed, the reverse strict inequality for $\eta\ne0$ would
contradict the definition after dividing $\eta$ by its norm.

Let $\pi:E\to\mathcal U(\mathcal H)$ be a unitary representation,
and let $P_i$ be the orthogonal projection onto its subspace
of $B_i$-fixed vectors. Since $B_i\lhd E_i$, this subspace
and its orthogonal complement are $E_i$-invariant; hence
$P_i\pi(q)=\pi(q)P_i$ for $q\in E_i$. Apply
\eqref{eq:relative-gap} to the restriction of $\pi$ to the
orthogonal complement and to $\eta=\xi-P_i\xi$. We obtain
\begin{equation}\label{eq:relative-projection}
 \delta_i\|\xi-P_i\xi\|
 \leq\max_{q\in Q_i}
 \|(I-P_i)(\pi(q)\xi-\xi)\|
 \leq\max_{q\in Q_i}\|\pi(q)\xi-\xi\|.
\end{equation}
For every $b\in B_i$, the vector $P_i\xi$ is fixed by $b$.
Consequently,
\begin{equation}\label{eq:relative-all-B}
 \|\pi(b)\xi-\xi\|
 \leq2\|\xi-P_i\xi\|
 \leq\frac{2}{\delta_i}
       \max_{q\in Q_i}\|\pi(q)\xi-\xi\|.
\end{equation}

Put $Q=\bigcup_{i=1}^sQ_i$, $\delta=\min_i\delta_i$ and
$\varepsilon=\delta/(4m)$. Suppose that $\|\xi\|=1$ and
$\max_{q\in Q}\|\pi(q)\xi-\xi\|\leq\varepsilon$.
By \eqref{eq:relative-all-B},
$\|\pi(b)\xi-\xi\|\leq1/(2m)$ for every
$b\in\bigcup_iB_i$.
For $g=b_1\cdots b_k$, with $k\leq m$ and
$b_j\in\bigcup_iB_i$, unitarity and the triangle inequality give
\[
 \|\pi(g)\xi-\xi\|
 \leq\sum_{j=1}^{k}\|\pi(b_j)\xi-\xi\|
 \leq\frac{k}{2m}\leq\frac12.
\]
The closed convex hull $C$ of $\{\pi(g)\xi:g\in E\}$ is
contained in the closed ball of radius $1/2$ about $\xi$;
therefore $0\notin C$. The unique vector of minimum norm
in $C$ is nonzero. As $\pi(E)$ preserves $C$ and norms,
uniqueness makes this vector fixed by $E$. Thus the finite
set $Q$ and $\varepsilon>0$ satisfy the definition of
property $\mathrm{(T)}$ for $E$.
\end{proof}

\begin{proposition}\label{prop:propertyT}
The groups \(H\), \(\wt G\), and \(G\) are finitely generated
and have Kazhdan's property \(\mathrm{(T)}\).
\end{proposition}

\begin{proof}
By \cref{thm:EJZ}, $\EL_3(A)$ and $\EL_3(R)$ have
property $\mathrm{(T)}$.

For $j=1,2,3$, put
\[
 U_j^{\mathrm{col}}=\{U(we_j^{\mathsf T}):w\in A^3\}.
\]
The group $\langle L(\EL_3(A)),U_j^{\mathrm{col}}\rangle$
is isomorphic to $\EL_3(A)\ltimes A^3$, since
\[
 L(\ell)U(we_j^{\mathsf T})L(\ell)^{-1}
       =U((\ell w)e_j^{\mathsf T}).
\]
By \cref{thm:Kassabov}, its pair with
$U_j^{\mathrm{col}}$ has relative property $\mathrm{(T)}$.
The diagonal group $L(\EL_3(A))$ itself has property
$\mathrm{(T)}$; for this subgroup, take $E_i=B_i$ in
\cref{lem:bounded-relative}. Every $X\in M_3(A)$ is the sum of its three
column matrices, so each element $U(X)L(\ell)\in H$ is a
product of at most four elements from these four subgroups.
\Cref{lem:bounded-relative} proves that $H$ has property
$\mathrm{(T)}$.

For $i=1,2,3$, put
\[
 U_i^{\mathrm{row}}=
       \{U(e_iw):w\in R^{1\times3}\}.
\]
The relations
\[
 \begin{aligned}
 M(r)U(e_iw)M(r)^{-1}&=U(e_iwr^{-1}),\\
 M(r)V(v)M(r)^{-1}&=V(rv)
 \end{aligned}
\]
identify the pairs
\[
 \bigl(\langle M(\EL_3(R)),U_i^{\mathrm{row}}\rangle,
      U_i^{\mathrm{row}}\bigr),\qquad
 \bigl(\langle M(\EL_3(R)),V(R^3)\rangle,V(R^3)\bigr)
\]
with the row and column pairs in \cref{thm:Kassabov}.
Hence each has relative property $\mathrm{(T)}$.
The groups $L(\EL_3(A))$ and $M(\EL_3(R))$ have property
$\mathrm{(T)}$ by \cref{thm:EJZ}; for these diagonal subgroups
we again take $E_i=B_i$ in \cref{lem:bounded-relative}.

For $z\in R^3$ set $X_z=ze_1^{\mathsf T}$; then
$X_ze_1=z$ and \eqref{eq:block-conjugations} gives
\[
 Z(z)=[U(X_z),V(e_1)].
\]
Every $U(X)$ is a product of three elements from the row
subgroups. The commutator $U(X_z)V(e_1)U(X_z)^{-1}V(e_1)^{-1}$
therefore uses at most $3+1+3+1=8$ factors from these
subgroups and $V(R^3)$. In
\eqref{eq:factorization}, the other blocks contribute at most
$1+3+1+1$ factors. Consequently every element of $\wt G$
is a product of at most $8+1+3+1+1=14$ elements from
\[
 L(\EL_3(A)),\quad M(\EL_3(R)),\quad
 U_1^{\mathrm{row}},\ U_2^{\mathrm{row}},\ U_3^{\mathrm{row}},
 \quad V(R^3).
\]
\Cref{lem:bounded-relative} proves property $\mathrm{(T)}$
for $\wt G$. Its quotient $G$ also has property
$\mathrm{(T)}$.

A discrete group with property $\mathrm{(T)}$ is finitely
generated. Indeed, if $Q$ is a finite Kazhdan set and
$K=\langle Q\rangle$, the quasi-regular representation on
$\ell^2(E/K)$ has a $Q$-fixed unit vector. Property
$\mathrm{(T)}$ gives an $E$-fixed vector, so $[E:K]$ is finite.
Since $K$ is finitely generated, so is $E$. This applies to
$H$, $\wt G$, and $G$.
\end{proof}

\subsection{Finite quotients and non-LEF groups}

\begin{lemma}\label{lem:no-finite-ring}
No unital ring containing $A$ admits a unital homomorphism to a
nonzero finite ring.
\end{lemma}

\begin{proof}
It suffices to consider a homomorphism $A\to S$ with $S$ finite
and nonzero. Write bars for images. Since
$\bar\zeta^2+\bar\zeta+1=0$ in characteristic two,
$\bar\zeta\neq1$, while $\bar\zeta^3=1$. Hence
$\ord(\bar\zeta)=3$.

Let $m=\ord(\bar x)$. As $\bar x$ and $\bar x^3$ are conjugate,
they have the same order, and so $\gcd(m,3)=1$. On the other hand,
$\bar x^m\bar y=\bar\zeta^m\bar y\bar x^m$ implies
$\bar\zeta^m=1$, hence $3\mid m$, a contradiction.
The assertion for a larger ring follows by restriction.
\end{proof}

\begin{lemma}\label{lem:EL-finite-quotients}
Let \(S\) be a unital ring with no nonzero finite unital quotient.
For \(n\geq3\), every homomorphism from \(\EL_n(S)\) to a
finite group is trivial.
\end{lemma}

\begin{proof}
Let $\phi:\EL_n(S)\to F$, with $F$ finite, and set
\[
 I=\{a\in S:\phi(e_{ij}(a))=1\text{ for all }i\ne j\}.
\]
For each $i\ne j$, the map $a\mapsto\phi(e_{ij}(a))$
is a homomorphism from the additive group of $S$ to $F$.
There are finitely many pairs $(i,j)$, so $I$ is an additive
subgroup of finite index in $S$.

Let $a\in I$, $b\in S$, and $p\ne q$. Choose an index
$r$ distinct from $p$ and $q$ (here $n\geq3$). The
Steinberg relation gives
\[
 \begin{aligned}
 \phi(e_{pq}(ab))&=\phi([e_{pr}(a),e_{rq}(b)])=1,\\
 \phi(e_{pq}(ba))&=\phi([e_{pr}(b),e_{rq}(a)])=1.
 \end{aligned}
\]
Since $p\ne q$ was arbitrary, $ab,ba\in I$. Hence $I$ is
a two-sided ideal. If $I\ne S$, then $S/I$ is a
nonzero finite unital ring, contrary to the hypothesis.
Hence $I=S$, and $\phi$ is trivial on every elementary
generator.
\end{proof}

\begin{proposition}\label{prop:matrix-no-finite}
Neither \(\wt G\) nor \(G\) has a nontrivial finite quotient.
Both groups are non-LEF.
\end{proposition}

\begin{proof}
By \cref{lem:no-finite-ring,lem:EL-finite-quotients},
any homomorphism $\phi:\wt G\to F$ to a finite group
is trivial on $L(\EL_3(A))$ and $M(\EL_3(R))$.
For $c\in R$ and $1\leq i,j\leq3$, choose $a\ne j$.
The first identity in \eqref{eq:root-commutators} gives
\[
 U(cE_{ij})=[M(e_{aj}(-c)),U(E_{ia})].
\]
For $1\leq i\leq3$, choose $b\ne i$. The second identity gives
\[
 V(ce_i)=[M(e_{ib}(c)),V(e_b)].
\]
Since $\phi$ kills the $M$-block, both commutators have
trivial image. Hence $\phi$ kills $U(M_3(R))$ and
$V(R^3)$. For $z\in R^3$, put $X_z=ze_1^{\mathsf T}$.
Then
\[
 Z(z)=[U(X_z),V(e_1)],
\]
so $\phi$ kills $Z(R^3)$ as well. By
\eqref{eq:factorization}, $\phi$ is trivial on $\wt G$.
Any homomorphism from $G$ to a finite group yields one
from $\wt G$ by composition with the quotient map, so
$G$ has no nontrivial finite quotient either.

The subgroup $L(\EL_3(A))$ embeds in both groups by
\cref{lem:normal-subgroup} and is non-LEF by
\cref{prop:EL-nonlef}. As the LEF property passes to
subgroups, neither $\wt G$ nor $G$ is LEF.
\end{proof}

\section{The matrix \texorpdfstring{$Q$}{Q} and the nonsofic quotient}
\label{sec:Q}

\subsection{The condition needed for Kun--Thom}
\label{subsec:Q-criterion}

By \cref{prop:propertyT,prop:centralizer}, the groups
\(G,H\) have property \(\mathrm{(T)}\) and
\(\Cen_G(H)\) is not normal. The remaining hypothesis of
\cref{thm:KT} is that \(H\) be infranormal in \(G\).

\begin{proposition}[The matrix criterion]\label{prop:Q-criterion}
Suppose there is a matrix \(Q\in M_3(A)\) such that
\begin{equation}\label{eq:Q-conditions}
 \begin{gathered}
      Q\in\EL_3(R),\qquad Q^{-1}\notin M_3(A),\\
      \EL_3(R)=\langle\EL_3(A),Q\rangle.
 \end{gathered}
\end{equation}
Then \(H\) is infranormal in \(G=\wt G/Z(A^3)\),
and \(G\) is nonsofic.
\end{proposition}

\begin{proof}
Let $P_H$ be the compression semigroup from
\eqref{eq:compression}, and put $s=M(Q^{-1})\in G$.
We show that
\begin{equation}\label{eq:compressors}
 H\ \cup\ M(\EL_3(A))\ \cup\ V(A^3)\ \cup\ \{s\}
                         \subseteq P_H.
\end{equation}
Every element of $H$ normalizes $H$. For
$r\in\EL_3(A)$, the relations in
\eqref{eq:block-conjugations} give
\[
 M(r)L(\ell)M(r)^{-1}=L(\ell),\qquad
 M(r)U(X)M(r)^{-1}=U(Xr^{-1})\in U(M_3(A))
\]
for $\ell\in\EL_3(A)$ and $X\in M_3(A)$.
By \cref{prop:centralizer}, $V(A^3)$ centralizes $H$.
Finally, $s$ commutes with $L(\EL_3(A))$ and
\[
 sU(X)s^{-1}=U(XQ)\in U(M_3(A)),
                  \qquad X\in M_3(A),
\]
since $Q\in M_3(A)$. This proves \eqref{eq:compressors}.

Let $K_0$ be the subgroup generated by the four sets in
\eqref{eq:compressors}. Since $s^{-1}=M(Q)$ and
$\EL_3(R)=\langle\EL_3(A),Q\rangle$, we have
$M(\EL_3(R))\leq K_0$.
For $c\in R$ and $1\leq i,j\leq3$, choose $a\ne j$.
By \eqref{eq:root-commutators},
\[
 U(cE_{ij})=[M(e_{aj}(-c)),U(E_{ia})]\in K_0.
\]
Similarly, for $1\leq i\leq3$, choose $b\ne i$; then
\[
 V(ce_i)=[M(e_{ib}(c)),V(e_b)]\in K_0.
\]
Thus $U(M_3(R))\leq K_0$ and $V(R^3)\leq K_0$.
For every $z\in R^3$, the relation
\[
 Z(z)=[U(ze_1^{\mathsf T}),V(e_1)]
\]
gives $Z(R^3)\leq K_0$. Moreover,
$L(\EL_3(A))\leq H\leq K_0$. These five block subgroups
generate $G$ by \eqref{eq:factorization}, so $K_0=G$.
Since $K_0$ is generated by elements of $P_H$,
$H$ is infranormal in $G$.

Both $H$ and $G$ have property $\mathrm{(T)}$ by
\cref{prop:propertyT}, whereas $\Cen_G(H)$ is not normal
by \cref{prop:centralizer}. If $G$ were sofic,
\cref{thm:KT} would imply that $\Cen_G(H)$ is normal.
This contradiction proves that $G$ is nonsofic.
\end{proof}

\subsection{Construction of \texorpdfstring{$Q$}{Q}}
\label{subsec:Q-construction}

Let \(p_x,p_y,q_1,q_2\) be as in \eqref{eq:def-pq}.

\begin{lemma}\label{lem:x1-units}
The elements \(x-1\) and \(y-1\) belong to \(R^\times\).
\end{lemma}

\begin{proof}
The definition of \(R\) implies
\[
    p_x^{-1}=q_1^{-1}t^{-1}\in R,\qquad
    p_y^{-1}=q_2^{-1}t\in R.
\]
Using \eqref{eq:zeta}, we can factor
\begin{equation}\label{eq:poly-factor}
 p_x=(x-\zeta)(x-\zeta^2),\qquad
 p_y=(y-\zeta)(y-\zeta^2).
\end{equation}
The two factors in either product commute, and the product is a
unit of \(R\). Hence each factor is a unit; for instance,
\((x-\zeta)^{-1}=(x-\zeta^2)p_x^{-1}\).
Finally \(xy=\zeta yx\) gives
\[
   y^{-1}(x-\zeta)y=\zeta(x-1),\qquad
   x(y-\zeta)x^{-1}=\zeta(y-1).
\]
Both right-hand sides are therefore units in \(R\).
\end{proof}

\begin{proposition}\label{prop:Q-explicit}
The matrix
\begin{equation}\label{eq:Q-defined}
            Q=\operatorname{diag}(q_1,q_2,1)
\end{equation}
satisfies all three conditions in \eqref{eq:Q-conditions}.
\end{proposition}

\begin{proof}
The matrix \(Q\) has entries in \(A\), whereas
\eqref{eq:proper-ring} gives
\[
       Q^{-1}=\operatorname{diag}(q_1^{-1},q_2^{-1},1)
                                         \notin M_3(A).
\]

To prove that \(Q\) is elementary over \(R\), let
\[
 F=\operatorname{diag}(x-1,y-1,1)\in\GL_3(R),
       \qquad d=\operatorname{diag}(t^{-1},t,1).
\]
The matrix $d$ belongs to $\EL_3(A)$. Indeed, for
any unit $u$ in a ring, the $2$-by-$2$ identity
\[
 \begin{pmatrix}u&0\\0&u^{-1}\end{pmatrix}
 =\begin{pmatrix}1&u\\0&1\end{pmatrix}
  \begin{pmatrix}1&0\\-u^{-1}&1\end{pmatrix}
  \begin{pmatrix}1&u\\0&1\end{pmatrix}
  \begin{pmatrix}0&-1\\1&0\end{pmatrix}
\]
expresses the left side as a product of elementary matrices,
since
\[
 \begin{pmatrix}0&-1\\1&0\end{pmatrix}
      =e_{12}(-1)e_{21}(1)e_{12}(-1).
\]
By \eqref{eq:basic-relations},
\begin{align*}
 (x-1)t^{-1}(x-1)^{-1}
     &=t^{-1}(x^3-1)(x-1)^{-1}=t^{-1}p_x=q_1,\\
 (y-1)t(y-1)^{-1}
     &=t(y^3-1)(y-1)^{-1}=tp_y=q_2.
\end{align*}
Consequently \(Q=FdF^{-1}\). Conjugation by an invertible
diagonal matrix preserves \(\EL_3(R)\), since
\[
   \operatorname{diag}(f_i)e_{ij}(a)
          \operatorname{diag}(f_i)^{-1}
            =e_{ij}(f_i a f_j^{-1}).
\]
Hence \(Q\in\EL_3(R)\).

It remains to prove the generation property. Let
\(E=\langle\EL_3(A),Q\rangle\). Conjugating elementary matrices
gives
\begin{equation}\label{eq:Q-root}
   Qe_{31}(1)Q^{-1}=e_{31}(q_1^{-1}),\qquad
   Qe_{32}(1)Q^{-1}=e_{32}(q_2^{-1}).
\end{equation}
In characteristic two, the elementary product
\[
 e_{ij}(1)e_{ji}(-1)e_{ij}(1)
\]
is the permutation matrix interchanging coordinates $i$ and
$j$. Hence all permutation matrices of size three lie in
$\EL_3(A)\subseteq E$. Conjugating \eqref{eq:Q-root} by them
shows that
\(e_{ij}(q_1^{-1})\) and \(e_{ij}(q_2^{-1})\) belong to
\(E\) for every \(i\neq j\).

Consider the set of available coefficients
\[
       T=\{a\in R:e_{ij}(a)\in E\text{ for every }i\neq j\}.
\]
For $a,b\in T$, the identities
\[
 e_{ij}(a)e_{ij}(b)=e_{ij}(a+b),\qquad
 e_{ij}(a)^{-1}=e_{ij}(-a),\qquad
 [e_{ij}(a),e_{jk}(b)]=e_{ik}(ab)
\]
(for distinct $i,j,k$ in the last identity) show that $T$
is closed under addition, additive inverses, and multiplication.
Since $A\subseteq T$, it contains $1$; hence $T$ is a
unital subring of $R$.
By construction \(A\subseteq T\), and the preceding
conjugations give \(q_1^{-1},q_2^{-1}\in T\). Thus
\(R=A[q_1^{-1},q_2^{-1}]\subseteq T\), whence \(T=R\).
Every elementary root subgroup over \(R\) is therefore contained
in \(E\), proving
\(\EL_3(R)=\langle\EL_3(A),Q\rangle\).
\end{proof}

\subsection{Proof of Theorem~\ref{thm:nonsofic-quotient}}
\label{subsec:proof-second}

By \cref{prop:amenability}, the division ring \(D=\Frac(A)\)
is countable and algebraically amenable. The ring \(R\) of
\eqref{eq:def-R} is a finitely generated proper extension of
\(A\) inside \(D\). Thus the block group
\[
             \wt G\leq\EL_7(R)\leq\EL_7(D)
\]
is well defined. By \cref{lem:normal-subgroup},
\(N=Z(A^3)\) is an infinite elementary abelian normal
\(2\)-subgroup.

\Cref{prop:propertyT,prop:matrix-no-finite} establish that
\(\wt G\) and \(G=\wt G/N\) are finitely generated Kazhdan
groups with no nontrivial finite quotients, and that neither is
LEF. Finally, \cref{prop:Q-explicit} supplies a matrix satisfying
\eqref{eq:Q-conditions}, so \cref{prop:Q-criterion} makes the
embedded subgroup \(H\cong\EL_3(A)\ltimes M_3(A)\) infranormal
and proves that \(G\) is nonsofic.

The quotient by \(N\) is essential to the last step: the
centralizer obstruction is a statement about \(G\), not a proof
that its matrix-group cover \(\wt G\) is nonsofic.\hfill\(\square\)

\vi
\noindent
\emph{G\'abor Elek},  Alfr\'ed R\'enyi Institute of Mathematics, Budapest, Hungary.

\noindent
\texttt{elek.gabor.math[at]gmail.com}

\end{document}